\documentclass[11pt]{amsart}
\usepackage[utf8]{inputenc}
\usepackage[british]{babel}
\usepackage{amsmath,amssymb,amsthm}
\usepackage{mathrsfs}
\usepackage{graphicx}
\usepackage{url}

\newtheorem{theorem}{Theorem}[section]
\newtheorem{lemma}[theorem]{Lemma}
\newtheorem{proposition}[theorem]{Proposition}
\newtheorem{corollary}[theorem]{Corollary}
\theoremstyle{definition}
\newtheorem{definition}[theorem]{Definition}
\newtheorem{example}[theorem]{Example}
\theoremstyle{remark}
\newtheorem{remark}[theorem]{Remark}

\begin{document}

\title{Dynamics of monotone circle maps}

\author{Ricardo Coutinho}
\address{Grupo de Física Matemática, Universidade de Lisboa, and
Departamento de Matemática, Instituto Superior Técnico, Universidade de
Lisboa, Av.\ Rovisco Pais 1, 1049-001 Lisboa, Portugal}
\email{Ricardo.Coutinho@tecnico.ulisboa.pt}


\begin{abstract}
We study the dynamics of orientation-preserving circle maps whose lifts
$f:\mathbb{R}\rightarrow\mathbb{R}$ are non-decreasing and of degree one,
without assuming continuity or injectivity. For rational rotation number,
each trajectory is either eventually periodic or converges monotonically to a
periodic orbit of one of the one-sided limits $f^{-}$ or $f^{+}$, which need
not be an orbit of $f$ (a ghost orbit). For irrational rotation number, we
prove the existence of a continuous semiconjugacy to the rotation, unique up
to an additive constant, and show that the $\omega$-limit set does not depend
on the initial point and is the set of one-sided growth points of the
semiconjugacy. Hence, for continuous or strictly increasing maps, this set is
either $\mathbb{R}$ or a Cantor set, whereas in general it may be any
non-empty closed set without isolated points that is invariant under integer
translations. Since the $\omega$-limit set is not, in general, invariant, we
introduce the essential invariant set: an uncountable subset of the
$\omega$-limit set, without isolated points, completely invariant,
independent of the values of the map at its discontinuities, and on which
the map is topologically conjugate to a rotation restricted to an invariant
set.
\end{abstract}

\maketitle

\section{Introduction and notation}

We shall consider $\mathscr{M}$, the space of lifts of orientation-preserving circle
maps, that is, the set of functions $f:\mathbb{R\rightarrow R}$ that are of degree one and
non-decreasing; symbolically,\ \[
f\left(  x+1\right)  =f\left(  x\right)  +1\quad\text{and}\quad x<y\Rightarrow
f\left(  x\right)  \leqslant f\left(  y\right)  .
\]

To each function $f\in\mathscr{M}$ there corresponds a map $\varphi:S^{1}\rightarrow S^{1}$ given by the formula $\varphi\left(
e^{i2\pi\alpha}\right)  =e^{i2\pi f\left(  \alpha\right)  }$.
Although other (equivalent) definitions are possible, for simplicity we may
say that $\varphi$ is an orientation-preserving circle map if it has this form with
$f\in\mathscr{M}$.

Note that $\mathscr{M}$ contains functions that are not necessarily surjective or
injective (that is, that are not necessarily continuous or strictly
increasing).

We shall also consider the following subsets of $\mathscr{M}$: the one formed by
continuous maps \[
\mathscr{C=}\left\{  f\in\mathscr{M}:f\quad\text{is continuous}\right\}
,
\] and the one formed by maps that strictly preserve order
\[
\mathscr{S}=\left\{  f\in\mathscr{M}:x<y\Rightarrow f\left(  x\right)
<f\left(  y\right)  \right\}  .
\]

Although the dynamics is well known for the maps in \[
\mathscr{H}=\mathscr{C}\cap\mathscr{S},
\] the circle
homeomorphisms, and even for the maps in $\mathscr{C}$ or in $\mathscr{S}$, there is no complete
description in the literature of the dynamics of arbitrary maps in $\mathscr{M}$. By a
description of the dynamics of a map $f$ we mean a description of the
evolution of each trajectory of $f$, including the characterisation of each
$\omega$-limit set. This is the aim of the present paper: to describe
qualitatively the possible trajectories of the dynamics on the circle
generated by each $f\in\mathscr{M}$, generalising some of the known results in $\mathscr{C}$ and in
$\mathscr{S}$ in a unified way to all maps in $\mathscr{M}$.

Indeed, whereas the study of continuous, not necessarily injective,
orientation-preserving maps (that is, in $\mathscr{C}$) was carried out (even in a
generalised form for non-monotone functions) in the early 1980s (see for
example \cite{NewhousePalisTakens}), (general) studies of discontinuous but injective maps (that
is, in $\mathscr{S}$) appeared later and are less developed (see for example \cite{Brette,Kozyakin}).
Nevertheless, the known results in the generalised setting addressed by the
present work (that is, in $\mathscr{M}$) rest on the seminal papers of Rhodes and
Thompson \cite{RhodesThompson1,RhodesThompson2}; the first of these papers shows the existence of the rotation
number and studies the existence of periodic orbits when the rotation number
is rational; the second proves the continuity of the rotation number in $\mathscr{S}$
(continuity in $\mathscr{C}$ was already known) and shows that the rotation number is
discontinuous when regarded as defined on $\mathscr{M}$ (see also \cite{Coutinho1,Coutinho2}). We shall
build on these two works to develop the description of the trajectories of the
maps in $\mathscr{M}$; let us begin by recalling some of the results obtained there,
while establishing some notation that will be used throughout this text.

For each $f\in\mathscr{M}$ the following limit (the rotation number of $f$) exists and
is independent of $x\in\mathbb{R}$ \cite{RhodesThompson1}:

\[
\nu\left(  f\right)  =\lim_{n\rightarrow\infty}\frac{f^{n}\left(  x\right)
}{n}.
\]

On $\mathscr{M}$ the rotation number is a non-decreasing (non-linear) functional:
$f\leqslant g\ \Rightarrow\ \nu\left(  f\right)
\leqslant\nu\left(  g\right)  .$ Moreover, we may have $\nu\left(  f^{-}\right)
<\nu\left(  f^{+}\right)  $, where \[
f^{-}\left(  x\right)  =\lim_{%
\substack{\delta\rightarrow0\\\delta>0}}f\left(  x-\delta\right)  \quad\text{and}\quad f^{+}\left(  x\right)  =\lim_{%
\substack{\delta\rightarrow0\\\delta>0}}f\left(  x+\delta\right)  ,
\] that is, in certain circumstances
the rotation number can be changed by modifying the map at a single point of
discontinuity \cite{RhodesThompson1}.

Since we are interested in the dynamics projected onto the circle, and not
directly in a dynamics on $\mathbb{R}$, it is convenient to adopt the following
definition of orbit (we use the notation $\mathbb{N}=\left\{  n\in\mathbb{Z}:n\geqslant0\right\}  $, $\mathbb{Z}%
^{+}=\left\{  n\in\mathbb{Z}:n>0\right\}  $ and $f^{0}\left(  x\right)  \equiv
x$).

\begin{definition} If $f\in\mathscr{M}$, an \textbf{orbit} of $f$ is a set of the form%

\[
\left\{  f^{k}\left(  x_{0}\right)  +m:\ k\in\mathbb{N}\ ,\quad m\in
\mathbb{Z}\right\}  ,
\]
where $x_{0}\in\mathbb{R}$. This \textbf{orbit} is \textbf{periodic} if there exist $p\in\mathbb{Z}$,
$q\in\mathbb{Z}^{+}$ such that $f^{q}\left(  x_{0}\right)  =x_{0}+p$. \end{definition}

Note that, owing to the monotonicity of the maps, we can order different
trajectories once we know the ordering of one trajectory:%

\[
x<y<f^{k}\left(  x\right)  \quad\Rightarrow\quad f^{n}\left(  x\right)
\leqslant f^{n}\left(  y\right)  \leqslant f^{n+k}\left(  x\right)  .
\] However,
different trajectories may coalesce $f^{n}\left(  x\right)  =f^{n}\left(
y\right)  $ (in the case $f\notin\mathscr{S}$).

A first elementary result, which tells us practically everything about the
dynamics of the maps in $\mathscr{M}$, is the following; it states that the iterates
of $f\in\mathscr{M}$ are ordered as the iterates of a rotation (with the same rotation
number):

\begin{theorem} \label{TeoWikiOrder}Let $m,p\in\mathbb{Z}$ and $n,q\in\mathbb{N}$ and $f\in\mathscr{M}$; then \[
n\,\nu+m<q\,\nu+p\quad\Rightarrow\quad\forall x\in\mathbb{R}\quad f^{n}\left(
x\right)  +m<f^{q}\left(  x\right)  +p,
\] where $\nu=\nu\left(  f\right)  $. \end{theorem}

This is a well-known result in various contexts and in several equivalent
forms, often more concise; it appears in practically every text on monotone
circle maps; in the generalised setting of the present paper we may refer to
Lemma 3.2 in \cite{Coutinho1}. It allows us to order any iterates $f^{n}\left(  x\right)  +m$ and $f^{q}\left(  x\right)  +p$ except
in the case $n\,\nu+m=q\,\nu+p$, with $n\neq q$, which can only occur when the rotation number
is rational. We therefore have the following corollary.

\begin{corollary} \label{LemaOrdem}Choose $f\in\mathscr{M}$ such that $\nu\left(  f\right)
=\nu\in\mathbb{R}\setminus\mathbb{Q}$. For any $m,p\in\mathbb{Z}$ and $n,q\in\mathbb{N}$, the
following equivalences hold \begin{align*}
\exists x\in\mathbb{R}\quad f^{n}\left(  x\right)  +m<f^{q}\left(  x\right)
+p\quad &  \Leftrightarrow\quad n\,\nu+m<q\,\nu+p\\
&  \Leftrightarrow\ \forall x\in\mathbb{R}\quad f^{n}\left(  x\right)
+m<f^{q}\left(  x\right)  +p
\end{align*}

\end{corollary}

Therefore, whereas in the case of a rational rotation number equal to $p/q$ we
must describe how the iterates of $f^{q}$ behave starting from each point, in
the case of an irrational rotation number it will suffice to describe the
$\omega$-limit sets. As in the definition of orbit, since we are only interested
in the projection onto the circle, we shall adopt the following definition:

\begin{definition} \label{DefOmegaLimite}Given $f\in\mathscr{M}$ and $x\in\mathbb{R}$, the $\omega$\textbf{-limit set} of $x$ under
$f$ is the set defined by the following expression%

\begin{multline*}
\boldsymbol{\omega}\left(  f,x\right)  =\left\{  y\in\mathbb{R}:\exists
n_{j}\in\mathbb{N},m_{j}\in\mathbb{Z}\text{ such that }\right. \\
\left. n_{j}\rightarrow+\infty\text{ and }f^{n_{j}}\left(  x\right)
-m_{j}\rightarrow y\right\}  .
\end{multline*}

\end{definition}

To analyse the speed of convergence to the $\omega$-limit set, more information
about each $f\in\mathscr{M}$ will in principle be needed; by dividing $\mathscr{M}$ into
subclasses it will be possible, for certain subclasses, to answer this
question (see for example \cite{Graczyk}); in the present paper, however, we shall not
analyse convergence for subclasses other than the general ones: $\mathscr{M}$, $\mathscr{S}$,
$\mathscr{C}$ and $\mathscr{H}$; so the results in this text will also be general and hence
coarse. Our focus will be on how the $\omega$-limit set depends on changes to the
map at its discontinuities only (in the case $f\notin\mathscr{C}$).

The functions in $\mathscr{M}$ are not invertible in general; however, we may
associate with each $f\in\mathscr{M}$ the pseudo-inverse functions $f^{-1_{-}}$ and $f^{-1_{+}}$ defined
by \begin{gather*}
f^{-1_{-}}\left(  y\right)  =\sup\left\{  x\in\mathbb{R}:f\left(  x\right)
<y\right\}  \quad\text{and}\\
f^{-1_{+}}\left(  y\right)  =\sup\left\{  x\in\mathbb{R}:f\left(  x\right)
\leqslant y\right\}  .
\end{gather*} Clearly $f^{-1_{-}},f^{-1_{+}}\in\mathscr{M}$. If $f\in\mathscr{C}$, then $f^{-1_{-}},f^{-1_{+}}\in\mathscr{S}$. If $f\in\mathscr{S}$, then $f^{-1_{-}}=f^{-1_{+}}\in\mathscr{C}$. This
duality explains the correspondence between the results known in $\mathscr{C}$ and in
$\mathscr{S}$.

One can also check that we always have \[
f^{-1_{-}}\circ f\left(  x\right)  \leqslant x\leqslant f^{-1_{+}}\circ
f\left(  x\right)  ,
\] and, in the case $h\in\mathscr{C}$, $h\circ h^{-1_{\ast}}\left(
x\right)  =x$
(where $h^{-1_{\ast}}\in\mathscr{M}$ is any pseudo-inverse of $h$, that is, $h^{-1_{-}}\leqslant h^{-1_{\ast}}\leqslant
h^{-1_{+}}$).

In this paper we shall show that, when the map $f$ has a rational rotation
number, all orbits converge to periodic orbits, even when the map itself has
no periodic orbits (Theorem \ref{TeoMainRational}); in this case there are trajectories
converging to a ghost periodic orbit (a periodic orbit of $f^{-}$ or of $f^{+}$
that is not an orbit of $f$). We illustrate the results obtained with two
examples.

In the case of an irrational rotation number, we shall show the existence of a
semiconjugacy to an irrational rotation, by a simple generalisation to $\mathscr{M}$
of what is well known for maps in $\mathscr{C}$ and $\mathscr{S}$ (Theorem \ref{TeorConjugIrra}). Next, also
in this latter case, we study the $\omega$-limit set and its relation to the
semiconjugacy (Theorem \ref{TeorOmegaIgualCrescim}); we deduce, as is also well known, that in $\mathscr{C}$
and in $\mathscr{S}$ the $\omega$-limit set can only be either $\mathbb{R}$ or a Cantor set, and
can only be $\mathbb{R}$ in the case of homeomorphisms $\mathscr{H}$ (Theorems \ref{TeorContCantor} and
\ref{TeorEstritaCrescCantor}). However, by means of a simple remark, we show that any non-empty
closed set without isolated points (and invariant under the addition of
integers) is the $\omega$-limit set of some function $f\in
\mathscr{M}$ (Remark \ref{ObsOutrosOmega}); to the
best of our knowledge, this fact had not been noticed in the existing
literature.

Finally, still in the irrational case, we observe that the $\omega
$-limit set is
not, in general, invariant under the dynamics, and we introduce a subset of it
(uncountable and without isolated points), the essential invariant set $\boldsymbol{\omega}^{\lozenge}$
(Definition \ref{DefInvEssencial}), which satisfies $f\left(
\boldsymbol{\omega}^{\lozenge}\right)  =f^{-1}\left(  \boldsymbol{\omega}^{\lozenge
}\right)  =\boldsymbol{\omega}^{\lozenge}$ (Propositions \ref{PropInvEssInvariante} and \ref{PropInvEssInvariantMesmo}) and
on which $f$ is bijective and topologically conjugate to an irrational
rotation restricted to an invariant subset with countable complement (Remark
\ref{ObsEquivRot}). In particular, every point of $\boldsymbol{\omega}^{\lozenge}$ has a bi-infinite trajectory,
which generalises to $\mathscr{M}$ and strengthens a result of Kozyakin \cite{Kozyakin},
obtained for $\mathscr{S}$.

\section{Rational rotation numbers}

Let us begin with a trivial (and well-known) remark which nevertheless
distinguishes monotone circle maps from other dynamical systems (including
non-monotone circle maps) and which it is important to bear in mind in order
to understand the present theory.

\begin{proposition} \label{ProNumRotRacional}Let $f\in\mathscr{M}$. If there exist $M\in\mathbb{Z}$, $N\in\mathbb{Z}^{+}$ and $x_{0}\in\mathbb{R}$ such that $f^{N}\left(
x_{0}\right)  =x_{0}+M$,
then the rotation number of $f$ is $\nu\left(  f\right)  =\dfrac{M}{N}$ and \[
f^{q}\left(  x_{0}\right)  =x_{0}+p,
\] where $p\in\mathbb{Z}$ and $q\in\mathbb{Z}^{+}$ are
coprime and such that $\dfrac{p}{q}=\dfrac{M}{N}$. \end{proposition}

\begin{proof} If $f^{N}\left(  x_{0}\right)  =x_{0}+M$, then $f^{kN}\left(
x_{0}\right)  =x_{0}+kM\ $ and the definition and existence of the rotation
number of $f$ immediately give $\nu\left(  f\right)
=\dfrac{M}{N}$.

Now let $n$ be the greatest common divisor of $M$ and $N$; then $M=np$
and $N=nq$, with $p\in\mathbb{Z}$ and $q\in\mathbb{Z}^{+}$ coprime.

Suppose, for a contradiction, that $f^{q}\left(  x_{0}\right)  <x_{0}+p$; since $f$, and hence $f^{kq}$, is
non-decreasing, we would have, for any $k\in
\mathbb{Z}^{+}$, \[
f^{\left(  k+1\right)  q}\left(  x_{0}\right)  \leqslant f^{kq}\left(
x_{0}+p\right)  =f^{kq}\left(  x_{0}\right)  +p.
\] Summing this relation from
$k=1$ to $n-1$ we would obtain $f^{nq}\left(  x_{0}\right)  \leqslant f^{q}\left(  x_{0}\right)  +\left(
n-1\right)  p<x_{0}+np$, contradicting $f^{N}\left(  x_{0}\right)  =x_{0}+M$.

In an entirely analogous way one shows that $f^{q}\left(  x_{0}\right)  >x_{0}+p$ cannot occur either, so that
$f^{q}\left(
x_{0}\right)  =x_{0}+p$. \end{proof}

The converse problem now arises: if $\nu\left(  f\right)  =p/q$, is there an orbit of $f$ with
period $q$? The answer is affirmative (and easy to show) in the case $f\in\mathscr{C}$
(see \cite{RhodesThompson1}). The general case was also studied in \cite{RhodesThompson1}; the answer is
negative in general, but we can still conclude that periodic orbits exist if
we suitably modify the function $f$ at its discontinuities only; we
summarise these results from \cite{RhodesThompson1} in the following theorem.

\begin{theorem} [\cite{RhodesThompson1}]Let $f\in\mathscr{M}$ have rotation number $\nu\left(  f\right)  =p/q$, where $p\in\mathbb{Z}$ and $q\in\mathbb{Z}^{+}$ are
coprime; then:

\begin{enumerate} \item If $f\in\mathscr{C}$, then there exists $x_{0}$ such that $f^{q}\left(
x_{0}\right)  =x_{0}+p.$

\item If $f\in\mathscr{S}$, then there exists $x_{0}$ such that $f^{q}\left(
x_{0}\right)  =x_{0}+p,$ or $\left.  f^{-}\right.  ^{q}\left(  x_{0}\right)
=x_{0}+p,$ or $\left.  f^{+}\right.  ^{q}\left(  x_{0}\right)  =x_{0}+p$.

\item There exist $g\in\mathscr{M}$ with $f^{-}\leqslant g\leqslant f^{+}$ and $x_{0}$ such that $g^{q}\left(  x_{0}\right)  =x_{0}+p.$ \end{enumerate}
\end{theorem}

We shall see in this paper that conclusion 2 of this theorem holds for
every $f\in\mathscr{M}$, and hence conclusion 3 follows from conclusion 2. But, rather than
merely settling the question of the existence of periodic orbits, we shall
describe all the possible trajectories of our dynamics in the following
theorem, where the notation $u_{n}\searrow
v_{n}$ means $\forall n\in\mathbb{N}\quad u_{n}-v_{n}>0$ and $\lim
\limits_{n\rightarrow\infty}\left(  u_{n}-v_{n}\right)  =0$; and $v_{n}\nearrow
u_{n}$ means the
same as $u_{n}\searrow v_{n}$.

\begin{theorem} \label{TeoMainRational}Let $f\in\mathscr{M}$ have rational rotation number $\nu\left(  f\right)  =p/q$, where $p\in\mathbb{Z}$ and
$q\in\mathbb{Z}^{+}$ are coprime. Then, for any $x_{0}\in\mathbb{R\ }$, one of the following statements holds:

\begin{enumerate} \item[a)] $\exists\ \underline{x}\in\mathbb{R},\ n_{0}\in\mathbb{N}:\quad
f^{n_{0}}\left(  x_{0}\right)  =\underline{x}\quad$ and $\quad f^{q}\left(
\underline{x}\right)  =\underline{x}+p$.

\item[b)] $\exists\ \underline{x}\in\mathbb{R}:\quad f^{n}\left(
x_{0}\right)  \searrow\left.  f^{+}\right.  ^{n}\left(  \underline{x}\right)
\quad$ and $\quad\left.  f^{+}\right.  ^{q}\left(  \underline{x}\right)
=\underline{x}+p$.

\item[c)] $\exists\ \underline{x}\in\mathbb{R}:\quad f^{n}\left(
x_{0}\right)  \nearrow\left.  f^{-}\right.  ^{n}\left(  \underline{x}\right)
\quad$ and $\quad\left.  f^{-}\right.  ^{q}\left(  \underline{x}\right)
=\underline{x}+p$. \end{enumerate} \end{theorem}

\begin{proof} Fix any $x_{0}\in\mathbb{R}$ and define the sequence \[
x_{n}=f^{nq}\left(  x_{0}\right)  -np.
\] Let us first note that it
satisfies the recurrence%

\[
x_{n+1}=f^{q}\left(  x_{n}\right)  -p.
\] On the other hand, since $\nu\left(  f\right)  =\dfrac{p}{q}$, by Theorem
\ref{TeoWikiOrder} we have $x_{0}-1<f^{nq}\left(  x_{0}\right)  -np<x_{0}+1$ for every natural number $n$, that is, the sequence
$x_{n}\ $ is bounded between $x_{0}-1$ and $x_{0}+1$: \[
\forall n\in\mathbb{N\qquad}-1<x_{n}-x_{0}<1.
\]

Concerning the first two terms ($x_{0}$ and $x_{1}$) of the sequence defined
above, we may make the following alternative assumptions: either ($\mathbf{i.}$) $x_{1}\leqslant x_{0}$
or ($\mathbf{ii.}$) $x_{1}>x_{0}$. The two cases are treated analogously, so we shall only
analyse case ($\mathbf{i.}$) in detail.

$\mathbf{i.}$ Suppose that $x_{1}\leqslant x_{0}$. Since $f^{q}$ is non-decreasing, we obtain by
induction that $x_{n+1}\leqslant x_{n}$ for all $n\in\mathbb{N}$. We may now consider the alternatives that
$x_{n}$ is not ($\mathbf{i.1.}$) or is ($\mathbf{i.2.}$) strictly decreasing:

$\mathbf{i.1.}$ If there is a natural number $m$ such that $x_{m+1}=x_{m}$, then $f^{q}\left(  x_{m}\right)  -p=x_{m}$, so in
this case statement $\mathbf{a}$) of this theorem holds with $\underline{x}=x_{m}$.

$\mathbf{i.2.}$ Suppose now that $\forall n\in\mathbb{N\quad}x_{n+1}%
<x_{n}$. In this case we have \begin{equation}
\forall k,n\in\mathbb{N\qquad}f^{k}\left(  x_{n+1}\right)  <f^{k}\left(
x_{n}\right)  . \label{EqDemIterLater0}%
\end{equation} Indeed, since $f$ is
non-decreasing we know that $f^{k}\left(  x_{n+1}\right)
\leqslant f^{k}\left(  x_{n}\right)  $, and equality cannot hold because, for
$\ell q\geqslant k$, it would lead to $f^{\ell q}\left(
x_{n+1}\right)  =f^{\ell q}\left(  x_{n}\right)  $ and hence $x_{n+\ell
+1}=x_{n+\ell}$, contrary to the hypothesis
$\mathbf{i.2.}$

We shall now prove the following relation between the iterates $k\in\mathbb{N}$ of $f$
and of its right-hand limit $f^{+}$ at the points of the sequence defined above:
\begin{equation}
\forall n\in\mathbb{N\qquad}\left.  f^{+}\right.  ^{k}\left(  x_{n+k+1}%
\right)  <f^{k}\left(  x_{n}\right)  . \label{EqDemIterLater}%
\end{equation} For $k=0$ this relation is the hypothesis $\mathbf{i.2.}$ that we are considering.
Assuming, as induction hypothesis, that (\ref{EqDemIterLater}) holds for some natural number
$k$ (and every $n\in\mathbb{N}$), we have (applying $f^{+}$ on the left-hand side, $f$
on the right-hand side and replacing $n$ by $n+1$) \[
f^{+}\circ\left.  f^{+}\right.  ^{k}\left(  x_{n+k+2}\right)  \leqslant f\circ
f^{k}\left(  x_{n+1}\right)  ,
\] so that, using
relation (\ref{EqDemIterLater0}), we conclude \[
\left.  f^{+}\right.  ^{k+1}\left(  x_{n+k+2}\right)  \leqslant f^{k+1}\left(
x_{n+1}\right)  <f^{k+1}\left(  x_{n}\right)  ,
\] which shows by induction that (\ref{EqDemIterLater}) holds
for every $k\in\mathbb{N}$.

Since $x_{n}$ is decreasing and bounded below, there exists%
\[
\underline{x}=\lim x_{n}%
\] and for
any $n$ we have $\left.  f^{+}\right.  ^{k}\left(  \underline
{x}\right)  \leqslant\left.  f^{+}\right.  ^{k}\left(  x_{n}\right)  $. Then relation (\ref{EqDemIterLater}) shows that $\left.
f^{+}\right.  ^{k}\left(  \underline{x}\right)  <f^{k}\left(  x_{n}\right)  $, and since
$f^{k}\left(  x_{n}\right)  \leqslant\left.  f^{+}\right.  ^{k}\left(
x_{n}\right)  $, we get \begin{equation}
\forall n,k\in\mathbb{N\qquad}\left.  f^{+}\right.  ^{k}\left(  \underline
{x}\right)  <f^{k}\left(  x_{n}\right)  \leqslant\left.  f^{+}\right.
^{k}\left(  x_{n}\right)  . \label{EqDemIterLater1}%
\end{equation} Using also the right-continuity of $\left.  f^{+}\right.  ^{k}$ ($\lim\limits_{n\rightarrow\infty}\left.  f^{+}\right.  ^{k}\left(
x_{n}\right)  =\left.  f^{+}\right.  ^{k}\left(  \underline{x}\right)  $), we
conclude that for any $k\in\mathbb{N}$ \begin{equation}
\lim\limits_{n\rightarrow\infty}f^{k}\left(  x_{n}\right)  =\left.
f^{+}\right.  ^{k}\left(  \underline{x}\right)  . \label{EqDemIterLater2}%
\end{equation} From relation (\ref{EqDemIterLater1}) with $k=q$ we
get%

\[
\left.  f^{+}\right.  ^{q}\left(  \underline{x}\right)  <f^{q}\left(
x_{n}\right)  =x_{n+1}+p\leqslant\left.  f^{+}\right.  ^{q}\left(
x_{n}\right)
\] and using (\ref{EqDemIterLater2}) we obtain $\left.  f^{+}\right.  ^{q}\left(
\underline{x}\right)  =\underline{x}+p$, from which the last part of
statement $\mathbf{b}$) of this theorem follows. The first part follows from $\left.  f^{+}\right.  ^{\ell}\left(  \underline{x}\right)  <f^{\ell
}\left(  x_{0}\right)  $,
which is obtained from (\ref{EqDemIterLater1}) with $n=0$, and from (\ref{EqDemIterLater2}) we get (with
$0\leqslant k<q$)%
\begin{align*}
\lim_{\ell\rightarrow\infty}f^{\ell}\left(  x_{0}\right)  -\left.
f^{+}\right.  ^{\ell}\left(  \underline{x}\right)   &  =\lim_{n\rightarrow
\infty}f^{nq+k}\left(  x_{0}\right)  -\left.  f^{+}\right.  ^{nq+k}\left(
\underline{x}\right) \\
&  =\lim_{n\rightarrow\infty}f^{k}\left(  x_{n}\right)  +np-\left.
f^{+}\right.  ^{k}\left(  \underline{x}\right)  -np\\
&  =0,
\end{align*} where we have used $\left.  f^{+}\right.  ^{nq}\left(  \underline{x}\right)
=\underline{x}+np$.

$\mathbf{ii.}$ Suppose now that $x_{1}>x_{0}$. Since $f^{q}$ is non-decreasing, we obtain by
induction that $x_{n+1}\geqslant x_{n}$. Analogously to case $\mathbf{i.}$, we may consider the
alternatives that $x_{n}$ is not ($\mathbf{ii.1.}$) or is strictly increasing ($\mathbf{ii.2.}$).

$\mathbf{ii.1.}$ If $x_{n}$ is not strictly increasing, we see as in $\mathbf{i.1.}$ that statement
$\mathbf{a}$) of the theorem holds.

$\mathbf{ii.2.}$ If $x_{n}$ is strictly increasing, an argument dual to that of $\mathbf{i.2.}$, now
using the left-hand limit $f^{-}$ of the function $f$, shows analogously that
statement $\mathbf{c}$) of the theorem holds. \end{proof}

We therefore conclude that any trajectory of $f\in
\mathscr{M}$ with rational rotation
number is either eventually periodic or converges asymptotically and
monotonically to a periodic orbit of one of the one-sided limits (the
right-hand limit $f^{+},$ or the left-hand limit $f^{-}$); these may be periodic
orbits of the map $f$ itself, but in general they need not be. Indeed, the
map $f$ may have no periodic orbits, but in that case the trajectories $f^{n}\left(  x_{0}\right)
$
converge to ghost periodic orbits, which do not exist as periodic orbits of
$f$.

\begin{example} Consider $f\left(  x\right)  =\dfrac{x+\left\lfloor x\right\rfloor }%
{2}+\dfrac{5}{6}\in\mathscr{M}$. The following figure shows the functions $f\operatorname{mod}1$ and
$f^{-}\operatorname{mod}1$:%

\begin{center}
\includegraphics[width=9.5729cm]{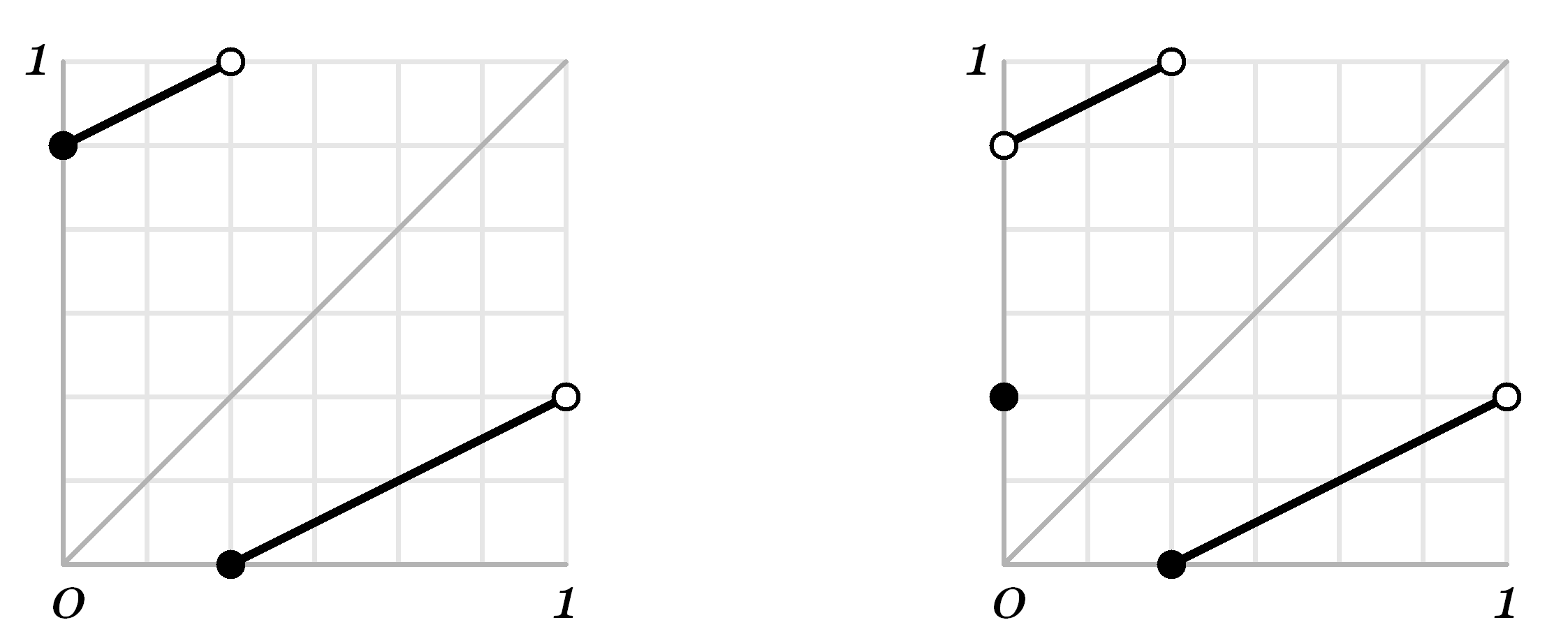}
\end{center} Then $f^{-}=\dfrac{x+\left\lceil x\right\rceil }{2}+\dfrac{1}{3}$ has the periodic orbit $\left\{  1/3,1\right\}  +\mathbb{Z}$. However, $f$ has
no periodic orbits. Indeed, in this case we can compute explicitly: if $\theta\in\left[  0,1/3\right[  $,
then for every $n\in\mathbb{N}$ we have \quad$f^{n}\left(  \theta\right)  =\left.
f^{-}\right.  ^{n}\left(  1/3\right)  -\dfrac{1/3-\theta}{2^{n}}$ (hence $f^{n}\left(  \theta\right)  \nearrow\left.  f^{-}\right.  ^{n}\left(
1/3\right)  $) and, if $\theta\in\left[  1/3,1\right[  $, we get
$f^{n}\left(
\theta\right)  =\left.  f^{-}\right.  ^{n}\left(  1\right)  -\dfrac{1-\theta
}{2^{n}}$ (hence $f^{n}\left(  \theta\right)  \nearrow\left.  f^{-}\right.
^{n}\left(  1\right)  $). \end{example}

By varying the value of $x_{0}$, in general any of the statements of the theorem
may be satisfied; however, there are maps $f$ for which, as $x_{0}$ varies,
only one or two of the situations described occur, although the conjunction of
statements $\mathbf{b})$ and $\mathbf{c})$ (for different $x_{0}$ and the same $f$) implies
$\mathbf{a})$ (for another $x_{0}$ and the same $f$); this can be shown using, for
example, Lemma 3 in \cite{RhodesThompson1}.

We know, for example, that if $f$ is a point of discontinuity of the
rotation number (that is, if $\nu\left(  f^{-}\right)  <\nu\left(
f^{+}\right)  $), then we are in case $\mathbf{a})$ of Theorem
\ref{TeoMainRational} (for any $x_{0}\in\mathbb{R\ }$; all trajectories are eventually periodic, see \cite{Coutinho1}).
Hence statements $\mathbf{b})$ and $\mathbf{c})$ of Theorem \ref{TeoMainRational} do not hold when $f$ is a
point of discontinuity of the rotation number. The same applies when $f$ is
conjugate to a rational rotation; in this case all orbits are periodic orbits.

Nevertheless, we can always say that if $f\in\mathscr{M}$ has a rational rotation number,
then $f^{-}$ or $f^{+}$ has periodic points. Indeed (from Theorem 2.1 in \cite{Coutinho1}),
we know that if the rotation numbers of $f$, $f^{-}$ and $f^{+}$ are not all equal,
then $f$ as well as $f^{-}$ and $f^{+}$ have periodic points; if the rotation
numbers are equal, applying Theorem \ref{TeoMainRational} to $f^{-}$ (with rational rotation
number) we conclude that $f^{-}$ or $f^{+}$ has periodic points.

We may also have situations in which periodic orbits of $f$ coexist with
ghost orbits:

\begin{example} \label{ExercFantasma3}Consider the function $f\in\mathscr{M}$ defined on $\left[  0,1\right[  $ by \[
f\left(  x\right)  =\left\{
\begin{array}
[c]{ccc}%
\left(  x+1\right)  /2 & \text{if} & x\in\left[  0,1/4\right[ \\
3/4 & \text{if} & x=1/4\\
\left(  3+2x\right)  /4 & \text{if} & x\in\left]  1/4,1/2\right] \\
x+5/8 & \text{if} & x\in\left]  1/2,5/8\right] \\
5/4 & \text{if} & x\in\left[  5/8,7/8\right] \\
x+3/8 & \text{if} & x\in\left[  7/8,1\right[
\end{array}
\right.  ,%
\raisebox{-1.9067cm}{\includegraphics[width=4.0703cm]{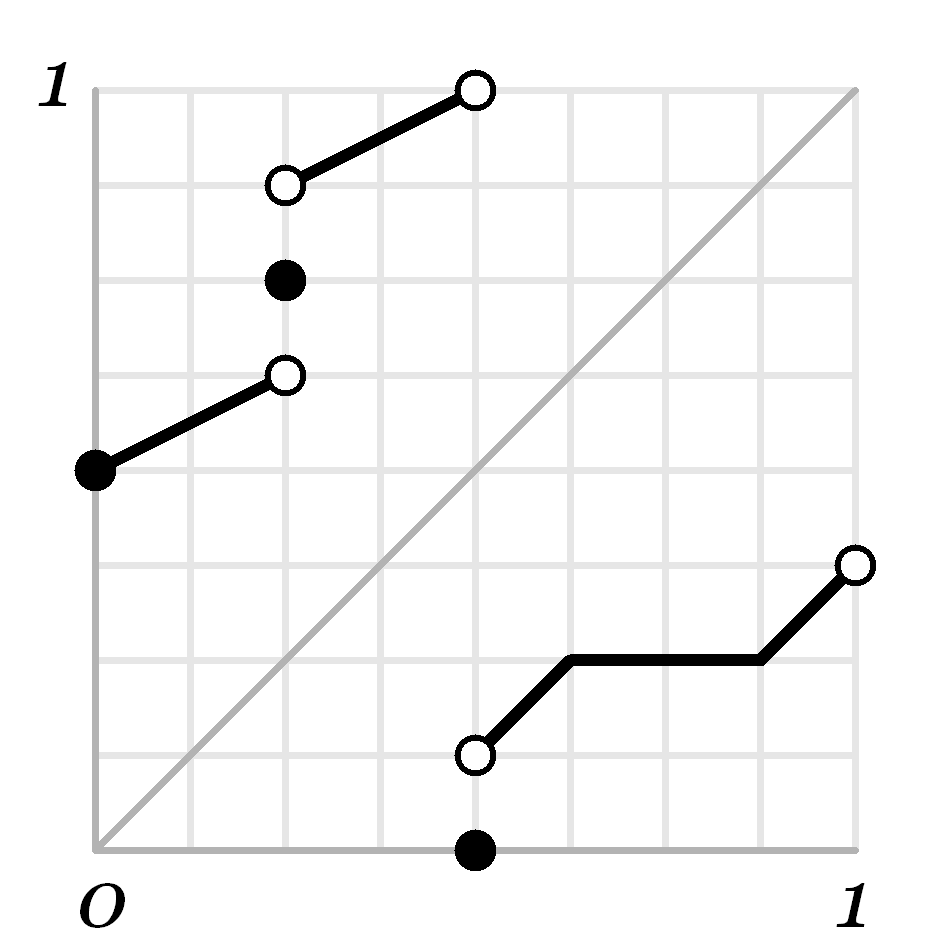}}
\] (the graph
shows the function $\varphi:S^{1}\rightarrow
S^{1}$, whose lift is $f$; $\varphi\left(  x\right)  =f\left(
x\right)  -\left\lfloor f\left(  x\right)  \right\rfloor $). One can check that:
$\mathbf{a)}$ trajectories with initial point $0$ or $1/2$ lie on the orbit $\left\{  0,1/2\right\}  +\mathbb{Z}$;
$\mathbf{b)}$ trajectories with initial point in $\left]  0,1/4\right[  \cup\left]
1/2,5/8\right[  $ converge asymptotically from
the left to the ghost orbit $\left\{  1/4,5/8\right\}  +\mathbb{Z}$, which is an orbit of $f^{-}$; $\mathbf{c)}$
trajectories with initial point in $\left\{
1/4\right\}  \cup\left[  5/8,7/8\right]  $ lie, at least from order $1$
onwards, on the orbit $\left\{  1/4,3/4\right\}  +\mathbb{Z}$; $\mathbf{d)}$ trajectories with initial point in $\left]  1/4,1/2\right[
\cup\left]  7/8,1\right[  $
converge asymptotically from the right to the ghost orbit $\left\{  1/4,7/8\right\}  +\mathbb{Z}$, which is an
orbit of $f^{+}$.

Note also that the periodic orbits of $f$ (that is, $\left\{
0,1/2\right\}  +\mathbb{Z}$ and $\left\{  1/4,3/4\right\}  +\mathbb{Z}$) are
neither real nor ghost orbits of either of the one-sided limits $f^{-}$ or
$f^{+}$. \end{example}

\section{Irrational rotation numbers}

\subsection{Semiconjugacies and $\omega$-limit sets}

The following theorem is well known in the case of homeomorphisms $\mathscr{H}$, but
although the extension is immediate (even with the most classical proofs), it
is not stated in the literature for the general case of lifts in $\mathscr{M}$ (it
appears in \cite{Kozyakin} for the case $\mathscr{S}$). It states that any circle map with
irrational rotation number is semiconjugate to the rotation with the same
rotation number.

\begin{theorem} \label{TeorConjugIrra}Let $f\in\mathscr{M}$ have irrational rotation number $\nu\left(  f\right)  =\nu\in\mathbb{R}\setminus\mathbb{Q}$ and let $r_{\nu}\in\mathscr{M}$ be
the canonical lift of the rotation, defined by $r_{\nu}\left(  x\right)  =x+\nu$. Then there exists $h\in\mathscr{C}$
such that $h\circ f=r_{\nu}\circ h$. \end{theorem}

\begin{proof} From the proof of the existence of the rotation number (see \cite{RhodesThompson1}, or
Theorem A.1 in \cite{Coutinho1}) we know that for any $x\in\mathbb{R}$ the sequence $f^{n}\left(  x\right)  -n\,\nu$ is
bounded, so there exists $h\in\mathscr{M}$ defined by \[
h\left(  x\right)  \equiv\liminf\limits_{n\rightarrow\infty}\left(
f^{n}\left(  x\right)  -n\,\nu\right)
\] and $h\circ f\left(  x\right)  =\liminf\limits_{n\rightarrow\infty}\left(
f^{n+1}\left(  x\right)  -n\,\nu\right)  =\liminf\limits_{n\rightarrow\infty
}\left(  f^{n+1}\left(  x\right)  -\left(  n+1\right)  \,\nu\right)
+\nu=h\left(  x\right)  +\nu=r_{\nu}\circ h\left(  x\right)  $. From this equality
we obtain by induction%

\[
h\left(  f^{n}\left(  x\right)  -m\right)  =h\left(  x\right)  +n\,\nu-m,
\] and from the density of $\left\{  n\nu+m:\ n\in\mathbb{N}\ \text{and}\ m\in
\mathbb{Z}\right\}  $ in $\mathbb{R}$ we
know that the range of $h$ contains a dense set; hence, being a
non-decreasing function, $h$ is continuous. \end{proof}

Note that we could have defined $\bar{h}=\limsup\limits_{n\rightarrow
\infty}\left(  f^{n}\left(  x\right)  -n\,\nu\right)  $, still obtaining a function in $\mathscr{C}$
such that $\bar{h}\circ f=r_{\nu}\circ\bar{h}$. We shall see in Proposition \ref{ExercHunicoAmenosConstAdd} that any function
satisfying these conditions is uniquely determined up to an additive constant,
and hence $\bar{h}=h+c$ with $c=\bar{h}\left(
0\right)  -h\left(  0\right)  $.

In the next corollaries we establish immediate properties of the semiconjugacy
given by the last theorem. The first corollary shows that the semiconjugacy
$h$ is injective when restricted to any orbit of $f$.

\begin{corollary} \label{CoroHinjEmOrb}Under the conditions of the previous theorem we have, for any
$x\in\mathbb{R}$, $m,p\in\mathbb{Z}$ and $n,q\in\mathbb{N}$,%

\[
n\neq q\quad\Rightarrow\quad h\circ f^{n}\left(  x\right)  -m\neq h\circ
f^{q}\left(  x\right)  -p.
\]

\end{corollary}

\begin{proof} Since $h\circ f=r_{\nu}\circ h$, by induction we obtain $h\circ
f^{n}=r_{\nu}^{n}\circ h$. If for some $x\in\mathbb{R}$ we have
$h\circ
f^{n}\left(  x\right)  -m=h\circ f^{q}\left(  x\right)  -p$, then $r_{\nu}^{n}\circ h\left(  x\right)  -m=r_{\nu}^{q}\circ h\left(  x\right)
-p$, whence \[
n\nu-m=q\nu-p,
\] and since $\nu$ is irrational we get $n=q$.
\end{proof}

The next corollary shows that the semiconjugacy $h$ is constant on each
interval contained in the complement of the range of $f$.

\begin{corollary} \label{CoroHContNasDescont}Under the conditions of the previous theorem we have, for any
$x\in\mathbb{R}$, \[
h\circ f^{-}\left(  x\right)  =h\circ f\left(  x\right)  =h\circ f^{+}\left(
x\right)  .
\]

\end{corollary}

\begin{proof} Since $h\circ f=r_{\nu}\circ h$ and $h$ is continuous, we conclude that $h\circ f$ is
continuous. Hence (also using the continuity of $h$) \[
h\circ f\left(  x\right)  =\lim_{%
\substack{\delta\rightarrow0\\\delta>0}}h\circ f\left(  x+\delta\right)  =h\left(  \lim_{%
\substack{\delta\rightarrow0\\\delta>0}}f\left(  x+\delta\right)  \right)  =h\circ f^{+}\left(  x\right)  ,
\] and similarly for
the equality $h\circ f\left(  x\right)  =h\circ
f^{-}\left(  x\right)  $. \end{proof}

This last corollary shows that if $h$ semiconjugates $f$ to a rotation,
then the same $h$ also semiconjugates $f^{-}$ and $f^{+}$ to the same rotation;
consequently, if $\nu\left(
f\right)  $ is irrational, then $\nu\left(  f^{+}\right)  =\nu\left(
f^{-}\right)  =\nu\left(  f\right)  $.

The following corollary shows that the semiconjugacy $h$ is constant on each
interval on which $f$ is constant.

\begin{corollary} \label{CorFconst=>Hconst}Under the conditions of Theorem \ref{TeorConjugIrra} we have, for any $x,y\in\mathbb{R}$, \[
f\left(  x\right)  =f\left(  y\right)  \quad\Rightarrow\quad h\left(
x\right)  =h\left(  y\right)  .
\]

\end{corollary}

\begin{proof} If $f\left(  x\right)  =f\left(  y\right)  $, since $h\circ f=r_{\nu}\circ h$ we obtain $h\left(  x\right)  =h\left(  y\right)  $. \end{proof}

In the next corollary we see that the same function $h$ semiconjugates $f$
to $r_{\nu}$, as well as $f^{-1_{-}}$ to $r_{-\nu},$ and $f^{-1_{+}}$ to $r_{-\nu}$. In particular, we
conclude that if $f$ has (irrational) rotation number $\nu$, then $f^{-1_{-}}$ and
$f^{-1_{+}}$ have rotation number $-\nu$.

\begin{corollary} \label{CoroMesmaSemiconjParaInversas}Under the conditions of Theorem \ref{TeorConjugIrra}, for the same function
$h\in\mathscr{C}$, we have $h\circ f^{-1_{-}}=h\circ f^{-1_{+}}=r_{-\nu}\circ h$. \end{corollary}

\begin{proof} From Corollary \ref{CoroHContNasDescont} we know that $h\circ f^{-}=h\circ
f^{+}=r_{\nu}\circ h$ and hence%

\[
h\circ f^{-}\circ f^{-1_{-}}=h\circ f^{+}\circ f^{-1_{-}}.
\] Since
$f^{-}\circ f^{-1_{-}}\left(  x\right)  \leqslant x\leqslant f^{+}\circ
f^{-1_{-}}\left(  x\right)  $, we also have $h\circ f^{-}\circ f^{-1_{-}%
}\leqslant h\leqslant h\circ f^{+}\circ f^{-1_{-}}$. We conclude that $h=h\circ f^{-}\circ f^{-1_{-}}$ and therefore \[
r_{-\nu}\circ h=r_{-\nu}\circ h\circ f^{-}\circ f^{-1_{-}}=r_{-\nu}\circ
r_{\nu}\circ h\circ f^{-1_{-}}=h\circ f^{-1_{-}}.
\] Exactly
the same argument with $f^{-1_{+}}$ instead of $f^{-1_{-}}$ leads to $r_{-\nu}\circ h=h\circ f^{-1_{+}}$. \end{proof}

Based on Theorem \ref{TeorConjugIrra} and its corollaries, we shall study the asymptotic
behaviour of the iterates of orientation-preserving maps. To this end, we
consider the $\omega$-limit sets of lifts $f\in\mathscr{M}$ corresponding to these maps, in
accordance with Definition \ref{DefOmegaLimite}. The next two propositions give classical
results on these $\omega$-limit sets (see for example \cite{R99}).

\begin{proposition} \label{PropConjOmegaLimiteFechadoNvazio}Given $f\in\mathscr{M}$ and $x\in\mathbb{R}$, the set $\boldsymbol{\omega}\left(  f,x\right)  $ is closed and non-empty.
\end{proposition}

\begin{proposition} \label{ProContOmegaInvaria}Let $f\in\mathscr{C}$; then $\boldsymbol{\omega}\left(  f,x\right)  =f\left(  \boldsymbol{\omega}\left(  f,x\right)  \right)  $. \end{proposition}

Note that so far our considerations on the sets $\boldsymbol{\omega}\left(  f,x\right)  $ are general and do not
require the rotation number to be irrational. In particular, if $f\in\mathscr{M}$ is such
that $\nu\left(  f\right)  \in\mathbb{Q}$, then the proof of Theorem \ref{TeoMainRational} shows that $\boldsymbol{\omega}\left(  f,x\right)  $ is a periodic
orbit of $f$ or of one of its one-sided limits $f^{-}$ or $f^{+}$, and it is
easy to find examples of functions $f\in\mathscr{M}$ for which there exist $x$ and $x^{\prime}$
such that $\boldsymbol{\omega}\left(  f,x\right)  \neq
\boldsymbol{\omega}\left(  f,x^{\prime}\right)  $ --- see Example \ref{ExercFantasma3}. In contrast, for functions $f\in\mathscr{M}$ with
irrational rotation number we shall see that all points $x$ have the same
$\omega$-limit set. We shall show this by proving that the $\omega$-limit set is
completely determined by the semiconjugacy $h$. To establish this result, we
first prove the following lemma.

\begin{lemma} \label{LemaNoMeio}Let $f\in\mathscr{M}$ be such that $\nu\left(  f\right)
=\nu\in\mathbb{R}\setminus\mathbb{Q}$ and let $h\in\mathscr{C}$ be such that $h\circ
f=r_{\nu}\circ h$ (in
accordance with Theorem \ref{TeorConjugIrra}). If $h\left(
x\right)  <h\left(  y\right)  $, then for any $z\in\mathbb{R}$ and $N\in\mathbb{N}$ there
exist $n\in\mathbb{N}$ and $m\in\mathbb{Z}$ such that $n>N$ and \[
x<f^{n}\left(  z\right)  -m<y.
\]

\end{lemma}

\begin{proof} Take $x$, $y$ such that $h\left(  x\right)  <h\left(  y\right)  $, $z\in\mathbb{R}$ and $N\in\mathbb{N}$. By the density of
irrational rotations, there exist $n\in\mathbb{N}$ and $m\in\mathbb{Z}$ such that $n>N$
and%

\[
h\left(  x\right)  -h\left(  z\right)  <n\nu-m<h\left(  y\right)  -h\left(
z\right)  .
\] From $h\circ f=r_{\nu}\circ h$ we get by induction $h\circ f^{n}\left(
z\right)  =n\nu+h\left(  z\right)  $, whence%

\[
h\left(  x\right)  <h\circ f^{n}\left(  z\right)  -m<h\left(  y\right)  .
\] But
$h\circ f^{n}\left(  z\right)  -m=h\left(  f^{n}\left(  z\right)
-m\right)  $, and since $h$ is non-decreasing, we conclude, as required, that $x<f^{n}\left(  z\right)  -m<y.$
\end{proof}

\begin{theorem} \label{TeorOmegaIgualCrescim}Let $f\in\mathscr{M}$ have rotation number $\nu\left(  f\right)  =\nu\in\mathbb{R}\setminus\mathbb{Q}$ and let $h\in\mathscr{C}$ be such that
$h\circ f=r_{\nu}\circ h$. Then for any $x\in\mathbb{R}$, \[
\boldsymbol{\omega}\left(  f,x\right)  =\left\{  y\in\mathbb{R}:\quad\forall
\delta>0\quad h\left(  y-\delta\right)  <h\left(  y+\delta\right)  \right\}
.
\] In other words, the set $\boldsymbol{\omega}\left(  f,x\right)  $ is the set of
one-sided growth points of $h$, that is, it coincides with the complement of
the set of points of constancy of $h$. \end{theorem}

\begin{proof} Let $y\in\mathbb{R}$ be such that $\forall\delta>0\quad h\left(  y-\delta\right)
<h\left(  y+\delta\right)  $. Then, by Lemma \ref{LemaNoMeio}, for each $k\in\mathbb{Z}^{+}$
there exist $n_{k}\in\mathbb{N}$ and $m_{k}\in\mathbb{Z}$ such that $n_{k+1}>n_{k}$ and%
\[
y-\frac{1}{k}<f^{n_{k}}\left(  x\right)  -m_{k}<y+\frac{1}{k}.
\] Then $f^{n_{k}}\left(  x\right)  -m_{k}$ converges
to $y$ and $n_{k}\rightarrow\infty$. Hence we conclude that $y\in\boldsymbol{\omega}\left(
f,x\right)  $.

Conversely, if $y$ is a point of constancy of $h$, then there exists $\varepsilon>0$
such that for any $z\in\left[  y-\varepsilon
,y+\varepsilon\right]  $ we have $h\left(  z\right)  =h\left(  y\right)  $. Hence, by Corollary \ref{CoroHinjEmOrb}, there can
be at most one $n\in\mathbb{N}$ such that, for some $m\in\mathbb{Z}$, $f^{n}\left(  x\right)
-m\in\left[  y-\varepsilon,y+\varepsilon\right]  $, and therefore $y\notin\boldsymbol{\omega}\left(  f,x\right)  $.
\end{proof}

\begin{corollary} \label{TeorOmegaIndeX}Let $f\in\mathscr{M}$ be such that $\nu\left(  f\right)
\in\mathbb{R}\setminus\mathbb{Q}$; then $\boldsymbol{\omega}\left(
f,x\right)  $ is independent of $x\in\mathbb{R}$.
\end{corollary}
By the preceding corollary, given $f\in\mathscr{M}$ with irrational rotation number $\nu\left(  f\right)  $,
we may define the $\omega$\textbf{-limit set }of $f$:%
\[
\boldsymbol{\omega}\left(  f\right)  =\boldsymbol{\omega}\left(  f,x\right)  .
\] We have thus
generalised to every $f\in\mathscr{M}$ this result, already well known in $\mathscr{H}$ (and in
$\mathscr{S}$, see Theorem 1 in \cite{Brette} and Corollary 3 in \cite{Kozyakin}).

\begin{corollary} \label{CoroOmegaSemIsolados}Let $f\in\mathscr{M}$ be such that $\nu\left(
f\right)  \in\mathbb{R}\setminus\mathbb{Q}$; then $\boldsymbol{\omega}\left(
f\right)  $ has no isolated points.
\end{corollary}

\begin{proof} This is an immediate consequence of Theorem \ref{TeorOmegaIgualCrescim}, noting that, since
$h$ is continuous, by the Intermediate Value Theorem it cannot have isolated
one-sided growth points. \end{proof}

We can now prove the uniqueness of the semiconjugacy in this case of
irrational rotation numbers.

\begin{proposition} \label{ExercHunicoAmenosConstAdd}Let $f\in\mathscr{M}$ be such that $\nu\left(  f\right)  =\nu\in\mathbb{R\setminus Q}$ and let $h_{1},h_{2}%
\in\mathscr{C}$ be such
that$\quad h_{1}\circ f=r_{\nu}\circ h_{1}\quad$and$\quad
h_{2}\circ f=r_{\nu}\circ h_{2}$.$\quad$Then there exists $\alpha\in\mathbb{R}$ such that for any $x\in\mathbb{R}$ \[
h_{1}\left(  x\right)  =\alpha+h_{2}\left(  x\right)  .
\]

\end{proposition}

\begin{proof} From $r_{\nu}^{n}\circ h_{i}=h_{i}\circ f^{n}$ it follows that%
\[
h_{1}\left(  x\right)  -h_{2}\left(  x\right)  =h_{1}\left(  f^{n}\left(
x\right)  -m\right)  -h_{2}\left(  f^{n}\left(  x\right)  -m\right)  ,\qquad
n\in\mathbb{N},\ m\in\mathbb{Z}.
\] Fix $y\in\boldsymbol{\omega}\left(  f\right)  $ and let $\alpha=h_{1}\left(
y\right)  -h_{2}\left(  y\right)  $. Then for
each $x\in\mathbb{R}$ there exists a sequence $f^{n_{k}}\left(  x\right)  -m_{k}\rightarrow y$, and by the continuity of the
functions $h_{1}$ and $h_{2}$ we obtain \[
h_{1}\left(  x\right)  -h_{2}\left(  x\right)  =h_{1}\left(  y\right)
-h_{2}\left(  y\right)  =\alpha.
\]

\end{proof}

By imposing some restrictions on $f$ we can give a better characterisation
of its $\omega$-limit set. Let us first recall the well-known result in the case
$f\in\mathscr{C}$.

\begin{theorem} \label{TeorContCantor}Let $f\in\mathscr{C}$ have irrational rotation number; then either $\boldsymbol{\omega}\left(  f\right)  =\mathbb{R}$ , or
$\boldsymbol{\omega}\left(  f\right)  $ is a Cantor set (that is, a non-empty closed set without isolated points
and with empty interior). If $f\in\mathscr{C}\setminus\mathscr{S}$ we can always conclude that $\boldsymbol{\omega}\left(  f\right)  $ is a
Cantor set. \end{theorem}

\begin{proof} We shall show that $\boldsymbol{\omega}\left(  f\right)  =\mathbb{R}$ whenever $\boldsymbol{\omega}\left(  f\right)  $ contains a non-empty open
interval $I_{0}$, which, together with the previous results, proves the theorem.
Let $x\in\mathbb{R}$; then, since every point of $I_{0}$ is an accumulation point of $f^{n}\left(  x\right)  -m$,
there exist natural numbers $n_{1}<n_{2}$ and integers $m_{1}$, $m_{2}$ such that $f^{n_{1}}\left(  x\right)
-m_{1}<f^{n_{2}}\left(  x\right)  -m_{2}$
and \[
\left[  f^{n_{1}}\left(  x\right)  -m_{1},f^{n_{2}}\left(  x\right)
-m_{2}\right]  \subset I_{0}\subset\boldsymbol{\omega}\left(  f\right)  .
\] Since by Proposition \ref{ProContOmegaInvaria} we have $f\left(
\boldsymbol{\omega}\left(  f\right)  \right)  \subset\boldsymbol{\omega}\left(
f\right)  $, we obtain for any $k\in\mathbb{N}$,
\[
\left[  f^{n_{1}+k\left(  n_{2}-n_{1}\right)  }\left(  x\right)
-m_{1},f^{n_{1}+\left(  k+1\right)  \left(  n_{2}-n_{1}\right)  }\left(
x\right)  -m_{2}\right]  \subset\boldsymbol{\omega}\left(  f\right)  .
\] But $\boldsymbol{\omega}\left(  f\right)  $ is invariant under the addition of integers, so (adding $k\left(  m_{1}-m_{2}\right)  $)
\[
\left[  f^{n_{1}+k\left(  n_{2}-n_{1}\right)  }\left(  x\right)  -\ell
_{k},f^{n_{1}+\left(  k+1\right)  \left(  n_{2}-n_{1}\right)  }\left(
x\right)  -\ell_{k+1}\right]  \subset\boldsymbol{\omega}\left(  f\right)  ,
\] where $\ell_{k}=m_{1}+k\left(  m_{2}-m_{1}\right)  $. In particular, the sequence (in $k$) $f^{n_{1}+k\left(  n_{2}-n_{1}\right)  }\left(
x\right)  -\ell_{k}$ is increasing;
if, for a contradiction, it were bounded, there would exist $w=\lim\limits_{k\rightarrow\infty}f^{n_{1}+k\left(  n_{2}-n_{1}\right)
}\left(  x\right)  -\ell_{k}$, which by
the continuity of $f$ would imply $f^{n_{2}-n_{1}}\left(  w\right)  =w+m_{2}-m_{1}$, contradicting $\nu
\in\mathbb{R}\setminus\mathbb{Q}$. Hence $f^{n_{1}+k\left(  n_{2}%
-n_{1}\right)  }\left(  x\right)  -\ell_{k}$ is
increasing but unbounded, so \begin{multline*}
\left[  f^{n_{1}}\left(  x\right)  -m_{1},+\infty\right[  \\
=\bigcup_{k=0}^{\infty}\left[  f^{n_{1}+k\left(  n_{2}-n_{1}\right)  }\left(  x\right)  -\ell
_{k},f^{n_{1}+\left(  k+1\right)  \left(  n_{2}-n_{1}\right)  }\left(
x\right)  -\ell_{k+1}\right]  \subset\boldsymbol{\omega}\left(  f\right)
\end{multline*}
and since $\boldsymbol{\omega}\left(  f\right)  $ is invariant under the
addition of integers we get $\boldsymbol{\omega}\left(  f\right)  =\mathbb{R}$.

If $f\notin\mathscr{S}$, then there exists $x<y$ such that $f\left(  x\right)
=f\left(  y\right)  $, and by Corollary \ref{CorFconst=>Hconst} and
Theorem \ref{TeorOmegaIgualCrescim} we conclude that $\left]  x,y\right[
\subset\mathbb{R\setminus}\boldsymbol{\omega}\left(  f\right)  $, so that $\boldsymbol{\omega}\left(  f\right)  \neq\mathbb{R}$ if $f\notin\mathscr{S}$. \end{proof}

The property $f\left(
\boldsymbol{\omega}\left(  f\right)  \right)  \subset\boldsymbol{\omega}\left(
f\right)  $ was essential in this proof; in general it can only be
guaranteed for continuous (surjective) lifts. However, for strictly increasing
(injective) lifts we have a similar property, stated in the following lemma.

\begin{lemma} \label{ProComplOmegaInv}Let $f\in\mathscr{S}$ have irrational rotation number; then $f\left(  \mathbb{R}\setminus
\boldsymbol{\omega}\left(  f\right)  \right)  \subset\mathbb{R}\setminus
\boldsymbol{\omega}\left(  f\right)  $. \end{lemma}

\begin{proof} Let $x\in\mathbb{R}\setminus\boldsymbol{\omega}\left(  f\right)  $ and $h\in\mathscr{C}$ be such that $h\circ f=r_{\nu}\circ h$ with $\nu=\nu\left(
f\right)  \in\mathbb{R}\setminus\mathbb{Q}$. Then, by Theorem
\ref{TeorOmegaIgualCrescim}, there exists $\delta>0$ such that $h$ is constant on the interval $\left[  x-\delta,x+\delta\right]  $.
Since $f$ is strictly increasing, we know that $f\left(  x\right)  \in\left]  f\left(  x-\delta\right)
,f\left(  x+\delta\right)  \right[  $. On the other hand,
\[
h\circ f\left(  x-\delta\right)  =h\left(  x-\delta\right)  +\nu=h\left(
x+\delta\right)  +\nu=h\circ f\left(  x+\delta\right)  ,
\] so $h$ is constant on $\left[  f\left(  x-\delta\right)  ,f\left(
x+\delta\right)  \right]  $. Hence \[
f\left(  x\right)  \in\left]  f\left(  x-\delta\right)  ,f\left(
x+\delta\right)  \right[  \subset\mathbb{R}\setminus\boldsymbol{\omega}\left(
f\right)
\] for any $x\in\mathbb{R}\setminus\boldsymbol{\omega}\left(  f\right)  $, as we wished to
show. \end{proof}

We can now prove an analogue of Theorem \ref{TeorContCantor} for functions in $\mathscr{S}$ (this
theorem is also known in the literature, see for example \cite{Brette}; the proof
given here, however, is original).

\begin{theorem} \label{TeorEstritaCrescCantor}Let $f\in\mathscr{S}\setminus\mathscr{C}$ have irrational rotation number $\nu\left(  f\right)  \in
\mathbb{R}\setminus\mathbb{Q}$. Then its
$\boldsymbol{\omega}%
$-limit set is a Cantor set. \end{theorem}

\begin{proof} By the previous results, $\boldsymbol{\omega}\left(  f\right)  $ is closed and has no isolated points. To
show that $\boldsymbol{\omega}\left(
f\right)  $ contains no non-empty open sets, we shall show that for any
$x<y$ such that $x,y\in\boldsymbol{\omega}\left(  f\right)  $ there is a point in $\left]  x,y\right[  \setminus\boldsymbol{\omega}\left(  f\right)  $.

Let $h\in\mathscr{C}$ be such that $h\circ f=r_{\nu}\circ h$. If $h\left(
x\right)  =h\left(  y\right)  $, then $\left]  x,y\right[  $ is contained in the set of
points of constancy of $h$, so $\left]
x,y\right[  \setminus\boldsymbol{\omega}\left(  f\right)  =\left]  x,y\right[  $, which establishes what we wanted. We
may therefore assume $h\left(
x\right)  <h\left(  y\right)  $.

Since $f$ is discontinuous, there exists $z\in\mathbb{R}$ such that $f^{-}\left(
z\right)  <f^{+}\left(  z\right)  $. Let $z_{0}\ $ be
such that \[
z_{0}\in\left]  f^{-}\left(  z\right)  ,f^{+}\left(  z\right)  \right[  .
\] By Corollary \ref{CoroHContNasDescont}, $h\ $ is constant on $\left[  f^{-}\left(  z\right)  ,f^{+}\left(  z\right)  \right]
$, so $z_{0}\notin\boldsymbol{\omega}\left(  f\right)  $. By
Lemma \ref{LemaNoMeio} there exist $n\in\mathbb{N}$ and $m\in\mathbb{Z}$ such that%
\[
x<f^{n}\left(  z_{0}\right)  -m<y.
\] It only remains
to show that $f^{n}\left(  z_{0}\right)  -m\notin\boldsymbol{\omega}\left(  f\right)  $. But $z_{0}-m\in\mathbb{R}\setminus\boldsymbol{\omega}\left(
f\right)  $, because $\boldsymbol{\omega}\left(  f\right)  $ is invariant under the addition
of integers, and therefore, by Lemma \ref{ProComplOmegaInv}, we have $f^{n}\left(  z_{0}\right)  -m=f^{n}\left(  z_{0}-m\right)
\in\mathbb{R}\setminus\boldsymbol{\omega}\left(  f\right)  $, as we wished to
show. \end{proof}

\begin{remark} \label{ObsOutrosOmega}Theorems \ref{TeorContCantor} and \ref{TeorEstritaCrescCantor} show that if $f\in\mathscr{M}$ is continuous or
strictly increasing, then $\boldsymbol{\omega}\left(
f\right)  $ can only be either the whole of $\mathbb{R}$ or a
Cantor set. However, there are other possibilities when $f$ does not satisfy
these conditions. Indeed, for any $h\in\mathscr{C}$ we can define $f\in\mathscr{M}$ by $f=h^{-1_{+}}\circ r_{\nu}\circ h$, with
$\nu\in\mathbb{R}\setminus\mathbb{Q}$, which, by the continuity of $h$, satisfies $h\circ f=r_{\nu}\circ h$; hence $\boldsymbol{\omega}\left(
f\right)  $ is the
set of one-sided growth points of the function $h$ given \textit{a priori}
(which may be any non-empty closed set without isolated points, provided it is
invariant under integer translations; see Corollary 4 in \cite{Coutinho3}). We may also
take $f=h^{-1_{\ast}}\circ r_{\nu}\circ h$, where $h^{-1_{\ast}}\in\mathscr{M}$ is any pseudo-inverse of $h$ (that is, such that
$h^{-1_{-}}\leqslant h^{-1_{\ast}}\leqslant h^{-1_{+}}$). \end{remark}

\begin{example} \label{ExemploOutroOmega}Consider $\nu\in\left[  0,1\right[
\setminus\mathbb{Q}$, $h\left(  x\right)  =\min\left\{  2x-\left\lfloor
x\right\rfloor ,\left\lceil x\right\rceil \right\}  $ and $g=h^{-1_{-}}\circ
r_{\nu}\circ h$. One can check that $h\in\mathscr{C}$ and,
for $0\leqslant
t<1$, \[
g\left(  t\right)  =\left\{
\begin{array}
[c]{lll}%
t+\frac{\nu}{2} & \text{if} & 0\leqslant t\leqslant\frac{1-\nu}{2}\\
t+\frac{\nu+1}{2} & \text{if} & \frac{1-\nu}{2}<t\leqslant\frac{1}{2}\\
1+\frac{\nu}{2} & \text{if} & \frac{1}{2}\leqslant t<1
\end{array}
\right.  .%
\raisebox{-2.0077cm}{\includegraphics[width=3.8836cm]{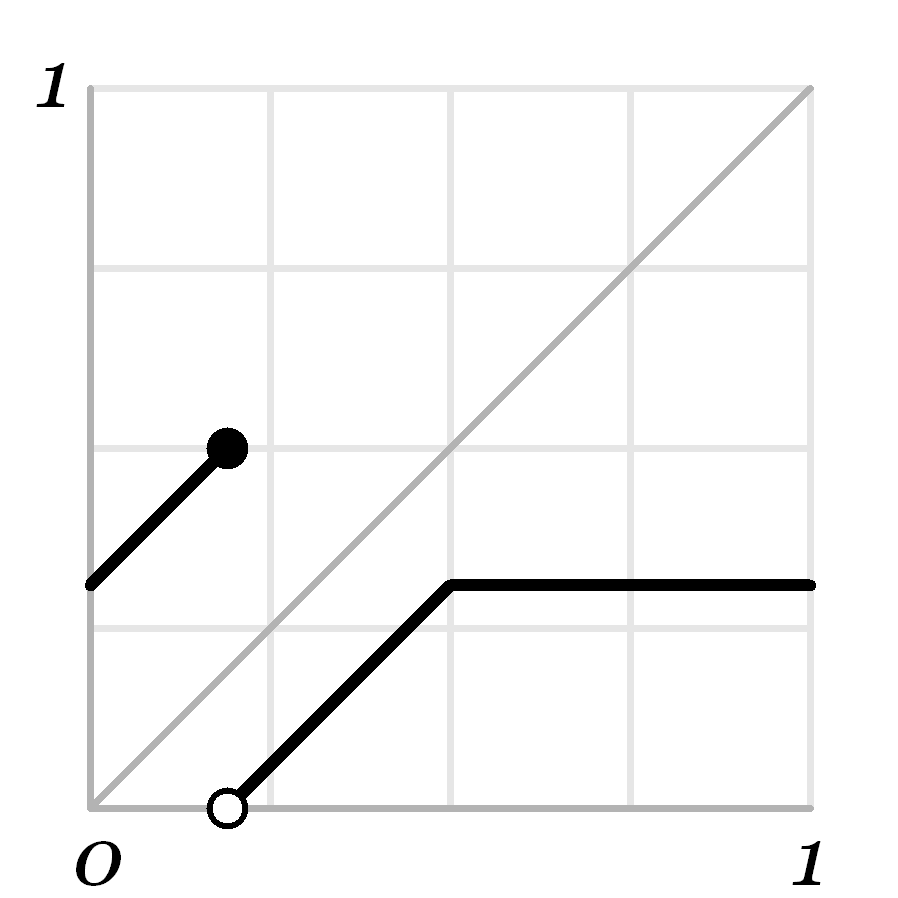}}
\] The figure above shows the function $g\operatorname{mod}1$. In this case $\nu\left(  g\right)  =\nu$
and $\boldsymbol{\omega}\left(  g\right)  =\left[
0,\frac{1}{2}\right]  +\mathbb{Z}$. \end{example}

\subsection{The essential invariant set}

Although the $\omega$-limit set has good topological properties, it is not, in
general, well behaved from a dynamical point of view (except in the case of
homeomorphisms $\mathscr{H}$). To justify this claim, it suffices to consider the
following example:

\begin{example} Consider $g_{c}\in\mathscr{M}$, which is constructed from the function $g$ of the
previous example by modifying only its value at the discontinuities, that is,
such that $g_{c}^{+}=g^{+}$ and $g_{c}\left(
\frac{1-\nu}{2}\right)  =c$, with $\frac{1}{2}<c<1$. The graph of $g_{c}\operatorname{mod}1$ is: \begin{center}
\includegraphics[width=3.8858cm]{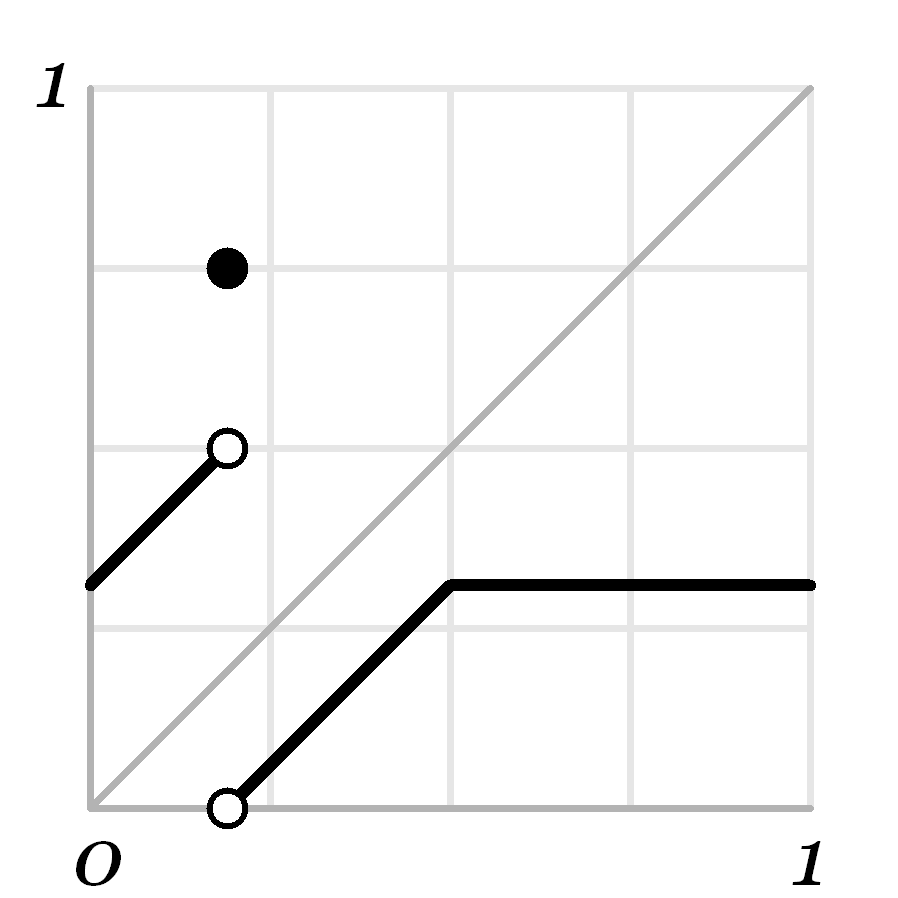}\end{center}
 Then $\boldsymbol{\omega}=\boldsymbol{\omega}\left(  g_{c}\right)  =\left[
0,\frac{1}{2}\right]  +\mathbb{Z}$,
\[
g_{c}\left(  \boldsymbol{\omega}\right)  =\left(  \left]  0,\tfrac{1}{2}\right[
\cup\left\{  c\right\}  \right)  +\mathbb{Z}\quad\text{;}\quad\quad g_{c}%
^{-1}\left(  \boldsymbol{\omega}\right)  =\mathbb{R}\setminus\left(  \left\{
\tfrac{1-\nu}{2}\right\}  +\mathbb{Z}\right)
\]%

\[
\mathbb{R}\setminus\boldsymbol{\omega}=\left]  \tfrac{1}{2},1\right[
+\mathbb{Z}\quad\text{;}\quad\quad g_{c}\left(  \mathbb{R}\setminus
\boldsymbol{\omega}\right)  =\left\{  \tfrac{\nu}{2}\right\}  +\mathbb{Z}.
\] Hence $g_{c}\left(  \boldsymbol{\omega}\right)  \not \subset \boldsymbol{\omega}$, $\boldsymbol{\omega}\not \subset g_{c}\left(  \boldsymbol{\omega}\right)  $, $g_{c}^{-1}\left(  \boldsymbol{\omega}\right)  \not \subset \boldsymbol{\omega}$, $\boldsymbol{\omega}\not \subset g_{c}^{-1}\left(  \boldsymbol{\omega}\right)  $, $g_{c}\left(  \mathbb{R}\setminus\boldsymbol{\omega}\right)  \not \subset
\mathbb{R}\setminus\boldsymbol{\omega}$ and $\mathbb{R}\setminus\boldsymbol{\omega}\not \subset g_{c}\left(  \mathbb{R}\setminus\boldsymbol{\omega}\right)  $. \end{example}

Of course, in the case $f\in\mathscr{C}$ we have $f\left(  \boldsymbol{\omega}\right)
=\boldsymbol{\omega}$, but it is possible to construct
continuous examples such that $f^{-1}\left(  \boldsymbol{\omega}\right)  \not \subset \boldsymbol{\omega}$ (for example, starting from a Denjoy
counterexample and making it constant on part of a wandering interval, equal
to the image of one of the endpoints of that interval; the same semiconjugacy
$h$ works for the modified function and, by Theorem \ref{TeorOmegaIgualCrescim}, the $\omega$-limit
set does not change). Also in the case $f\in
\mathscr{S}$ we cannot guarantee any kind of
invariance of $\boldsymbol{\omega}$ (apart from the property stated in Lemma \ref{ProComplOmegaInv}), as had
already been noted in \cite{Kozyakin}. We shall therefore construct a subset of $\boldsymbol{\omega}$
that has all kinds of invariance.

\begin{definition} \label{DefInvEssencial}Let $f\in\mathscr{M}$ have rotation number $\nu\left(  f\right)  =\nu\in\mathbb{R}\setminus\mathbb{Q}$ and let $h\in\mathscr{C}$ be such that
$h\circ f=r_{\nu}\circ h$. The \textbf{essential invariant} set of $f$ is defined by%
\[
\boldsymbol{\omega}^{\lozenge}\left(  f\right)  =h^{-1_{+}}\left(  \mathbb{R}%
\setminus\mathbb{D}\right)  ,
\]
where \[
\mathbb{D=}\left\{  n\nu+y:\quad n\in\mathbb{Z}\quad\text{and}\quad y\in
D_{h^{-1_{\ast}}}\right\}
\] and $D_{h^{-1_{\ast}}}=\left\{  x\in\mathbb{R}:\quad h^{-1_{-}}\left(  x\right)
<h^{-1_{+}}\left(  x\right)  \right\}  $ is the set of discontinuities of the pseudo-inverses of
$h$. \end{definition}

Note that $\boldsymbol{\omega}^{\lozenge}\left(  f\right)  $ is entirely
determined by $h$ and $\left\vert \nu\right\vert $, and therefore%

\[
\boldsymbol{\omega}^{\lozenge}\left(  f\right)  =\boldsymbol{\omega}^{\lozenge}\left(  f^{-}\right)  =\boldsymbol{\omega}^{\lozenge
}\left(  f^{+}\right)  =\boldsymbol{\omega}^{\lozenge}\left(  f^{-1_{-}}\right)
=\boldsymbol{\omega}^{\lozenge}\left(  f^{-1_{+}}\right)  .
\] Note also that, since $\mathbb{D}$ contains the discontinuities
of $h^{-1_{-}}$, we can write \[
\boldsymbol{\omega}^{\lozenge}\left(  f\right)  =h^{-1_{\ast}}\left(
\mathbb{R}\setminus\mathbb{D}\right)  ,
\] where $h^{-1_{\ast}}\in\mathscr{S}$ is any pseudo-inverse of $h$ (that
is, $h^{-1_{\ast}}\in\mathscr{M}$ such that $h^{-1_{-}}\leqslant h^{-1_{\ast}%
}\leqslant h^{-1_{+}}$). Moreover, since $\mathbb{D}$ is invariant under the
addition of $\nu$, we also conclude that \[
\forall x\in\boldsymbol{\omega}^{\lozenge}\left(  f\right)  \qquad f\left(
x\right)  =h^{-1_{\ast}}\circ r_{\nu}\circ h\left(  x\right)  ,
\] regardless of the choice of
$h^{-1_{\ast}}$. In other words, the dynamics of $f$ restricted to $\boldsymbol{\omega}^{\lozenge}\left(  f\right)  $ does not
depend on the values of $f$ at its discontinuities.

We shall now prove several properties of this set $\boldsymbol{\omega}^{\lozenge}\equiv\boldsymbol{\omega}^{\lozenge}\left(  f\right)  $, always assuming
$f\in\mathscr{M}$, $\nu\equiv\nu\left(  f\right)  \in\mathbb{R}%
\setminus\mathbb{Q}$ and that a function $h\in\mathscr{C}$ such that $h\circ f=r_{\nu}\circ h$ has been fixed. We
shall also write $\boldsymbol{\omega}\equiv\boldsymbol{\omega}\left(  f\right)  $.

\begin{proposition} \label{PropInvEssNiEnum}$\boldsymbol{\omega}^{\lozenge}$ is uncountable. \end{proposition}

\begin{proof} Since $h^{-1_{\ast}}$ is non-decreasing, the set $D_{h^{-1_{\ast}}}$ of its discontinuities is
countable, so $\mathbb{D}$ is also countable. Hence $\mathbb{R}\setminus\mathbb{D}$ is uncountable.

On the other hand, since $h$ is continuous, its pseudo-inverse $h^{-1_{+}}$ is
strictly increasing and hence injective. It follows that $\boldsymbol{\omega}^{\lozenge}=h^{-1_{+}}\left(  \mathbb{R}\setminus
\mathbb{D}\right)  $ has the same
cardinality as $\mathbb{R}\setminus
\mathbb{D}$. \end{proof}

\begin{proposition}
\label{PropInvEssContidoOmega}$\boldsymbol{\omega}^{\lozenge}\subset
\boldsymbol{\omega}.$
\end{proposition}

\begin{proof} Let $x\in\boldsymbol{\omega}^{\lozenge}$; then there exists $y\in\mathbb{R}$ such that $x=h^{-1_{+}}\left(  y\right)  $. Since $h$ is
continuous, $x$ is a right growth point of $h$, and therefore $x\in\boldsymbol{\omega}$ by
Theorem \ref{TeorOmegaIgualCrescim}. \end{proof}

In the next proposition we relate the ranges of the pseudo-inverses $h^{-1_{-}}$ and
$h^{-1_{+}}$ to $\boldsymbol{\omega}^{\lozenge}$ and $\boldsymbol{\omega}$.

\begin{proposition} \label{PropInvEssMenosOmega}We have $\boldsymbol{\omega}^{\lozenge}=h^{-1_{-}%
}\left(  \mathbb{R}\right)  \setminus h^{-1_{-}}\left(  \mathbb{D}\right)
\ =\ h^{-1_{+}}\left(  \mathbb{R}\right)  \setminus h^{-1_{+}}\left(
\mathbb{D}\right)  \ $ and \[
\boldsymbol{\omega}\setminus\boldsymbol{\omega}^{\lozenge}=h^{-1_{-}}\left(
\mathbb{D}\right)  \cup h^{-1_{+}}\left(  \mathbb{D}\right)  .
\] In particular $\boldsymbol{\omega}\setminus\boldsymbol{\omega}^{\lozenge}$ is countable. \end{proposition}

\begin{proof} Since $D_{h^{-1_{\ast}}}\subset\mathbb{D}$, the set $\mathbb{R}%
\setminus\mathbb{D}$ contains no points of discontinuity of
$h^{-1_{-}}$, and therefore $h^{-1_{-}}\left(  x\right)  =h^{-1_{+}}\left(
x\right)  $ for all $x\in\mathbb{R}\setminus\mathbb{D}$. Hence $h^{-1_{+}}\left(  \mathbb{R}\setminus\mathbb{D}\right)  =h^{-1_{-}}\left(
\mathbb{R}\setminus\mathbb{D}\right)  =\boldsymbol{\omega}^{\lozenge}$. Since $h^{-1_{+}}$ and $h^{-1_{-}}$
are strictly increasing and hence injective, we have \[
\boldsymbol{\omega}^{\lozenge}=h^{-1_{-}}\left(  \mathbb{R}\right)  \setminus
h^{-1_{-}}\left(  \mathbb{D}\right)  =h^{-1_{+}}\left(  \mathbb{R}\right)
\setminus h^{-1_{+}}\left(  \mathbb{D}\right)  ,
\] from which it
follows that $\boldsymbol{\omega}^{\lozenge}$ and $h^{-1_{-}}\left(
\mathbb{D}\right)  \cup h^{-1_{+}}\left(  \mathbb{D}\right)  $ are disjoint. On the other hand, by Theorem
\ref{TeorOmegaIgualCrescim}, $\boldsymbol{\omega}$ is the set of points at which $h$ grows on at least one side;
the left growth points of $h$ are exactly the elements of $h^{-1_{-}}\left(  \mathbb{R}\right)  $ and the
right growth points are exactly the elements of $h^{-1_{+}}\left(  \mathbb{R}%
\right)  $. We thus have \begin{align*}
\boldsymbol{\omega} &  =h^{-1_{-}}\left(  \mathbb{R}\right)  \cup h^{-1_{+}%
}\left(  \mathbb{R}\right)  \\
&  =h^{-1_{-}}\left(  \mathbb{R}\setminus\mathbb{D}\right)  \cup h^{-1_{-}%
}\left(  \mathbb{D}\right)  \cup h^{-1_{+}}\left(  \mathbb{R}\setminus
\mathbb{D}\right)  \cup h^{-1_{+}}\left(  \mathbb{D}\right)  \\
&  =\boldsymbol{\omega}^{\lozenge}\cup h^{-1_{-}}\left(  \mathbb{D}\right)  \cup
h^{-1_{+}}\left(  \mathbb{D}\right)  .
\end{align*} Hence
$\boldsymbol{\omega}\setminus\boldsymbol{\omega}^{\lozenge}=h^{-1_{-}}\left(
\mathbb{D}\right)  \cup h^{-1_{+}}\left(  \mathbb{D}\right)  $. Since $D_{h^{-1_{\ast}}}$ is countable (being the set of discontinuities of a
monotone function), $\mathbb{D}$ is also countable, and since $h^{-1_{-}}$ and $h^{-1_{+}}$ are
strictly increasing we conclude that $h^{-1_{-}}\left(  \mathbb{D}\right)  $, $h^{-1_{+}%
}\left(  \mathbb{D}\right)  $ and $h^{-1_{-}}\left(  \mathbb{D}\right)  \cup
h^{-1_{+}}\left(  \mathbb{D}\right)  $ are countable
sets. \end{proof}

From $\boldsymbol{\omega}^{\lozenge}\subset\boldsymbol{\omega}$ we know that the elements of $\boldsymbol{\omega}^{\lozenge}$ are one-sided growth points of
$h$; the next proposition shows that they are in fact points of strict
growth of $h$.

\begin{proposition} \label{PropInvEssIContPontCresEstr}All points of $\boldsymbol{\omega}^{\lozenge}$ are points of strict growth of $h$, that
is,%
\[
\boldsymbol{\omega}^{\lozenge}\subset\left\{  x\in\mathbb{R}:\quad h^{-1_{+}}\circ
h\left(  x\right)  =h^{-1_{-}}\circ h\left(  x\right)  \right\}  .
\]

\end{proposition}

\begin{proof} Let $x\in\boldsymbol{\omega}^{\lozenge}$; then there exists $y\in\mathbb{R}$ such that $x=h^{-1_{+}}\left(  y\right)  $ and $y\notin D_{h^{-1_{\ast}}}$, that is,
$x=h^{-1_{+}}\left(  y\right)  =h^{-1_{-}}\left(  y\right)  $. By the continuity of $h$ we get $y=h\left(  x\right)  $ and therefore%

\[
h^{-1_{-}}\circ h\left(  x\right)  =h^{-1_{-}}\left(  y\right)  =x=h^{-1_{+}%
}\left(  y\right)  =h^{-1_{+}}\circ h\left(  x\right)  .
\] The
equality $h^{-1_{+}}\circ h\left(  x\right)  =h^{-1_{-}}\circ h\left(
x\right)  $ holds if and only if $x$ is a point of strict growth of
$h$. \end{proof}

\begin{proposition}
\label{PropInvEssInvariante}$f\left(  \boldsymbol{\omega}^{\lozenge}\right)
=\boldsymbol{\omega}^{\lozenge}.$
\end{proposition}

\begin{proof} Let $x\in\boldsymbol{\omega}^{\lozenge}$; then there exists $y\in\mathbb{R}$ such that $x=h^{-1_{+}}\left(  y\right)  =h^{-1_{-}}\left(  y\right)  $ and $y+\nu,y,y-\nu\notin D_{h^{-1_{\ast}}}$. By the
continuity of $h$ we get $y=h\left(  x\right)  $ and therefore%
\[
y+\nu=h\left(  x\right)  +\nu=h\circ f\left(  x\right)  .
\] Hence $h^{-1_{-}}\left(  y+\nu\right)  \leqslant f\left(  x\right)  \leqslant
h^{-1_{+}}\left(  y+\nu\right)  $, and
since $y+\nu\notin D_{h^{-1_{\ast}}}$ we conclude that $f\left(  x\right)  =h^{-1_{+}}\left(  y+\nu\right)  $. Therefore $f\left(  x\right)  \in\boldsymbol{\omega}^{\lozenge}$, and so we have the
inclusion $f\left(  \boldsymbol{\omega}^{\lozenge}\right)  \subset
\boldsymbol{\omega}^{\lozenge}$.

Writing also $z=h^{-1_{+}}\left(  y-\nu\right)  $, we have $z\in
\boldsymbol{\omega}^{\lozenge}$, so the previous paragraph guarantees
(replacing $x$ by $z$ and $y$ by $y-\nu$) \[
f\left(  z\right)  =h^{-1_{+}}\left(  y\right)  .
\] But $h^{-1_{+}}\left(  y\right)  =x$, and the equality
$x=f\left(  z\right)  $ means that $x\in f\left(  \boldsymbol{\omega}^{\lozenge}\right)  $, which gives the remaining inclusion: $\boldsymbol{\omega}^{\lozenge}\subset
f\left(  \boldsymbol{\omega}^{\lozenge}\right)  $. \end{proof}

\begin{remark} \label{ObsEquivRot}Consequently $f$ is bijective on $\boldsymbol{\omega}^{\lozenge}\left(  f\right)  $. Indeed, surjectivity
follows from Proposition \ref{PropInvEssInvariante}, and injectivity from Proposition \ref{PropInvEssIContPontCresEstr}.
Moreover, $h$ restricted to $\boldsymbol{\omega}^{\lozenge}$ is a homeomorphism onto $\mathbb{R}\setminus\mathbb{D}$: its inverse
is the restriction of $h^{-1_{+}}$ to $\mathbb{R}\setminus\mathbb{D}$, and $h^{-1_{+}}$ is continuous at every point
that does not belong to $D_{h^{-1_{\ast}}}\subset\mathbb{D}$. Therefore $f$ restricted to $\boldsymbol{\omega}^{\lozenge}$ is
topologically conjugate to the rotation $r_{\nu}$ restricted to $\mathbb{R}\setminus\mathbb{D}$ (it follows
that $f$ restricted to $\boldsymbol{\omega}^{\lozenge}$ is continuous, even if $f$ is not). In
particular, for any point $x_{0}\in\boldsymbol{\omega}^{\lozenge}\left(  f\right)  $ its global orbit $\left\{  x_{n}:n\in\mathbb{Z}\right\}  +\mathbb{Z}$ is defined, where $x_{n}$
is given by \[
\forall n\in\mathbb{Z}\qquad x_{n}=h^{-1_{-}}\left(  h\left(  x_{0}\right)
+n\,\nu\right)  =h^{-1_{+}}\left(  h\left(  x_{0}\right)  +n\,\nu\right)
=f\left(  x_{n-1}\right)  .
\] \end{remark}

Therefore, every point of $\boldsymbol{\omega}^{\lozenge}$ has a bi-infinite trajectory, which
generalises to $\mathscr{M}$ and strengthens Theorem 6 of \cite{Kozyakin}, where it is shown
that, for $f\in\mathscr{S}$ with irrational rotation number, there exists at least one
point with a bi-infinite trajectory.

\begin{proposition} \label{PropInvEssFecho}The closure of $\boldsymbol{\omega}^{\lozenge}$ is $\boldsymbol{\omega}$. \end{proposition}

\begin{proof} Fixing $x\in\boldsymbol{\omega}^{\lozenge}\subset\boldsymbol{\omega}$, the invariance of $\boldsymbol{\omega}^{\lozenge}$ (Proposition \ref{PropInvEssInvariante}) and its
invariance under integer translations (because $\mathbb{D}$ is invariant under them)
ensure that $f^{n}\left(  x\right)
+m\in\boldsymbol{\omega}^{\lozenge}$ (with $n\in\mathbb{N}$ and $m\in\mathbb{Z}$). But, by Corollary \ref{TeorOmegaIndeX}, $\boldsymbol{\omega}$ is
(by definition) the set of limit points of $f^{n}\left(  x\right)
+m$; since $\boldsymbol{\omega}$ is closed and
contains $\boldsymbol{\omega}^{\lozenge}$, the closure of $\boldsymbol{\omega}^{\lozenge}$ is $\boldsymbol{\omega}%
$. \end{proof}

\begin{proposition} \label{PropInvEssInvariantMesmo}$f^{-1}\left(  \boldsymbol{\omega}^{\lozenge
}\right)  =\boldsymbol{\omega}^{\lozenge}$. \end{proposition}
\begin{proof} That $\boldsymbol{\omega}^{\lozenge}\subset f^{-1}\left(  \boldsymbol{\omega}%
^{\lozenge}\right)  $ follows immediately from Proposition \ref{PropInvEssInvariante};
indeed,%
\[
x\in\boldsymbol{\omega}^{\lozenge}\quad\Rightarrow\quad f\left(  x\right)  \in
f\left(  \boldsymbol{\omega}^{\lozenge}\right)  =\boldsymbol{\omega}^{\lozenge}%
\quad\Rightarrow\quad x\in f^{-1}\left(  \boldsymbol{\omega}^{\lozenge}\right)  .
\]

Conversely, now let $x\in f^{-1}\left(  \boldsymbol{\omega}^{\lozenge
}\right)  $. That is, $f\left(  x\right)  \in\boldsymbol{\omega}^{\lozenge}$, and from the same Proposition
\ref{PropInvEssInvariante} we get $f\left(  x\right)
\in f\left(  \boldsymbol{\omega}^{\lozenge}\right)  $. Hence there exists $x^{\prime
}\in\boldsymbol{\omega}^{\lozenge}$ such that $f\left(  x\right)  =f\left(
x^{\prime}\right)  $. Then, since
\[
h\left(  x\right)  +\nu=h\circ f\left(  x\right)  =h\circ f\left(  x^{\prime
}\right)  =h\left(  x^{\prime}\right)  +\nu,
\] we arrive at $h\left(  x\right)  =h\left(  x^{\prime}\right)  $. From Proposition \ref{PropInvEssIContPontCresEstr} we know that $x^{\prime}$ is a point
of strict growth of $h$, so $x^{\prime}=x$ and therefore $x\in\boldsymbol{\omega}^{\lozenge}\left(  f\right)  $. It follows that
$f^{-1}\left(  \boldsymbol{\omega}^{\lozenge}\right)  \subset\boldsymbol{\omega}^{\lozenge}$. \end{proof}

Finally, we shall see that, like $\boldsymbol{\omega}$, the set $\boldsymbol{\omega}^{\lozenge}$ has no isolated points.

\begin{proposition} \label{PropInvEssNiIsolado}$\boldsymbol{\omega}^{\lozenge}$ has no isolated points. \end{proposition}

\begin{proof} Let $x\in\boldsymbol{\omega}^{\lozenge}\left(  f\right)  $ and $\delta>0$; we want to show that \[
\left]  x-\delta,x+\delta\right[  \cap\boldsymbol{\omega}^{\lozenge}\left(
f\right)  \neq\left\{  x\right\}  .
\] By Proposition \ref{PropInvEssInvariante},
for any $m\in\mathbb{Z}$ and $n\in\mathbb{N}$ we have $f^{n}\left(  x\right)  -m\in\boldsymbol{\omega}^{\lozenge}$. On the other hand, since $\boldsymbol{\omega}^{\lozenge}\subset
\boldsymbol{\omega}$, we know that
there exist sequences $m_{k}\in\mathbb{Z}$ and $n_{k}\in\mathbb{Z}^{+}$ such that $y_{k}\equiv f^{n_{k}}\left(  x\right)
-m_{k}$ converges to $x$.
Since $\nu\left(  f\right)  \notin\mathbb{Q}$ we have $y_{k}\neq x$. We conclude that $y_{k}\in\boldsymbol{\omega}^{\lozenge}%
\cap\left]  x-\delta,x+\delta\right[  \setminus\left\{  x\right\}  $ when $k$ is sufficiently
large. \end{proof}

We can even prove a stronger property (which in general does not hold for
$\boldsymbol{\omega}$):

\begin{proposition} \label{PropInvEssNiNiIsolado}For any $x\in\boldsymbol{\omega}^{\lozenge}$ and $\delta>0$, we have \[
\left]  x-\delta,x\right[  \cap\boldsymbol{\omega}^{\lozenge}\left(  f\right)
\neq\emptyset\quad\text{and}\quad\left]  x,x+\delta\right[  \cap\boldsymbol{\omega}^{\lozenge}\left(  f\right)  \neq\emptyset.
\]

\end{proposition}

\begin{proof} Let $x\in\boldsymbol{\omega}^{\lozenge}$ and $\delta>0$. Then there exists $y\in\mathbb{R}$ such that $x=h^{-1_{-}}\left(  y\right)  =h^{-1_{+}}\left(
y\right)  $.

Since $h^{-1_{+}}$ is right-continuous (and strictly increasing), there exists $\varepsilon>0$
such that, if $y^{\prime}\in\left]
y,y+\varepsilon\right[  $, then $h^{-1_{+}}\left(  y\right)  <h^{-1_{+}%
}\left(  y^{\prime}\right)  <h^{-1_{+}}\left(  y\right)  +\delta$. Since $\mathbb{D}$ is countable, there exists $\tilde{y}\in\left]  y,y+\varepsilon
\right[  \setminus\mathbb{D}$;
then $z=h^{-1_{+}}\left(  \tilde
{y}\right)  \in\boldsymbol{\omega}^{\lozenge}$ and $x<z<x+\delta$, which proves $z\in\left]  x,x+\delta\right[  \cap\boldsymbol{\omega}^{\lozenge}\neq\varnothing$.

Analogously, since $h^{-1_{-}}$ is left-continuous, there exists $\varepsilon>0$ such that, if
$y^{\prime}\in\left]  y-\varepsilon,y\right[  $, then $h^{-1_{-}}\left(  y\right)  -\delta<h^{-1_{-}}\left(  y^{\prime
}\right)  <h^{-1_{-}}\left(  y\right)  $. Since $\mathbb{D}$ is countable, there exists $\tilde{y}\in\left]  y-\varepsilon,y\right[
\setminus\mathbb{D}$; then $z=h^{-1_{-}}\left(  \tilde{y}\right)
\in\boldsymbol{\omega}^{\lozenge}$
and $x-\delta<z<x$, which proves $z\in\left]
x-\delta,x\right[  \cap\boldsymbol{\omega}^{\lozenge}\neq\varnothing$. \end{proof}

\section*{Use of Generative-AI tools declaration}

The author declares that he has used Artificial Intelligence (AI) tools in
the creation of this article.

\emph{AI tools used:} Claude Opus 5.5 (Anthropic), in December 2026.

\emph{How were the AI tools used?} To revise the language of the original
Portuguese text, to detect mathematical typographical errors, to clarify some
steps of the proofs, to draft a first version of the abstract, and to
translate the paper into English. All suggestions were checked, and accepted,
modified or rejected, by the author, who takes full responsibility for the
content of the paper.

\emph{Where in the article is the information located?} Throughout the text,
in particular in the abstract and in the English translation.

\section*{Acknowledgements}

This work was funded by national funds through FCT -- Fundação para a
Ciência e a Tecnologia, I.P., under project UID/00208/2025 of the Grupo de
Física Matemática da Universidade de Lisboa
(\url{https://doi.org/10.54499/UID/00208/2025}).

\end{document}